\documentclass[final,3p,11pt,number]{elsarticle}
\usepackage{amsmath,amssymb,amsthm}
\usepackage{url}
\usepackage[bookmarksnumbered=true,hypertexnames=false,
  colorlinks=true]{hyperref}
\allowdisplaybreaks[1]
\numberwithin{equation}{section}
\newtheorem{theorem}{Theorem}[section]
\newtheorem{proposition}[theorem]{Proposition}
\newtheorem{lemma}[theorem]{Lemma}
\newtheorem{corollary}[theorem]{Corollary}
\newcommand{\Z}{\mathbb Z}
\newcommand{\Q}{\mathbb Q}
\newcommand{\R}{\mathbb R}
\newcommand{\T}{\mathbb T}
\newcommand{\PP}{\mathbf P}
\newcommand{\eps}{\varepsilon}
\newcommand{\dd}{\,\mathrm d}
\newcommand{\norm}[1]{\lVert#1\rVert}
\newcommand{\bx}{\mathbf x}
\newcommand{\by}{\mathbf y}
\newcommand{\CP}{C_{\mathrm P}}
\newcommand{\CC}{\mathcal C}
\DeclareMathOperator{\vol}{vol}
\DeclareMathOperator{\Pic}{Pic}
\DeclareMathOperator{\Br}{Br}

\begin{document}
\hypersetup{pdftitle={Points of bounded height on a diagonal cubic bundle with seven terms},
  pdfsubject={The Manin--Peyre conjecture and the secondary term},
  linkcolor=black,citecolor=black,urlcolor=black}
\begin{frontmatter}
\title{Points of bounded height on a diagonal cubic bundle with seven terms}
\author[a]{Xiaodong Zhao\corref{cor}}
 \ead{zhaoxiaodong@hnas.ac.cn}
\cortext[cor]{Corresponding author}
\address[a]{Institute of Mathematics, Henan Academy of Sciences,\\
Zhengzhou, Henan 450046, P.~R.~China}
\begin{abstract}
We prove the Manin--Peyre conjecture for the open subset of
$\sum_{i=1}^7 x_i y_i^3=0$ in $\mathbf P^6\times\mathbf P^6$
on which all coordinates are nonzero. For the anticanonical
height defined by the maximum norms, the number of rational
points of height at most $B$ is
$C_{\mathrm P}B\log B+C_1B+O_\varepsilon(B^{1-1/62+\varepsilon})$.
We identify Peyre's constant $C_{\mathrm P}$ and express
$C_1-C_{\mathrm P}$ as an absolutely convergent integral.
\end{abstract}
\end{frontmatter}
\thispagestyle{plain}
\setlength{\abovedisplayskip}{5.5pt plus 2pt minus 2pt}
\setlength{\belowdisplayskip}{5.5pt plus 2pt minus 2pt}

\section{Introduction}

Let $\Q$ be the field of rational numbers. In the product of
two projective spaces with homogeneous coordinates
$[\bx]=[x_1:\cdots:x_7]$ and $[\by]=[y_1:\cdots:y_7]$, consider
the hypersurface
\begin{equation}\label{eq:V}
 V=\{G=0\}\subset\PP^6\times\PP^6,\qquad
 G(\bx,\by)=\sum_{i=1}^7 x_i y_i^3 .
\end{equation}
Fixing $[\by]$ gives a hyperplane. Fixing $[\bx]$ with all
coordinates nonzero gives a smooth cubic fivefold. To determine
the secondary term we count on the hyperplanes individually
and on the cubic fibres in aggregate.

\subsection{The height and the main result}

Let $\Z$ and $\R$ denote the integers and the reals. Represent
$P=([\bx],[\by])\in V(\Q)$ by integral vectors with
$\gcd(x_1,\ldots,x_7)=\gcd(y_1,\ldots,y_7)=1$.
Each vector is unique up to sign. Write
$\norm{\mathbf z}_\infty=\max_i|z_i|$ for the maximum norm of a
vector $\mathbf z=(z_i)_i$. Put
\[
 u(P)=\norm{\bx}_\infty^6,\qquad v(P)=\norm{\by}_\infty^4 .
\]
By adjunction the anticanonical height associated with these norms
is $H(P)=u(P)v(P)$. The variety $V$ is smooth and Fano of Picard
rank two (Section~\ref{sec:peyre}). Manin's conjecture with
Peyre's refinement \cite{FMT,Peyre} predicts order $B\log B$
on a suitable open subset. One must restrict the count. The reduced fibre over
$[\bx]=[1:0:\cdots:0]$ is the hyperplane $y_1=0$. By Schanuel's theorem
\cite[Theorem~3]{Schanuel} for $\PP^5(\Q)$ this single
fibre contributes order $B^{3/2}$, which exceeds
$B\log B$.

We take $U=V\cap\{\prod_{i=1}^7 x_i y_i\ne0\}$. With $\#$ denoting
cardinality, define for real $B,S,T\ge1$
\begin{align*}
 N(B)&=\#\{P\in U(\Q): H(P)\le B\},\\
 M(S,T)&=\#\{P\in U(\Q): u(P)\le S,\ v(P)\le T\}.
\end{align*}
Write $\zeta$ for the Riemann zeta function, $\log$ for the
natural logarithm and $e(t)=\exp(2\pi\mathrm i t)$ for $t\in\R$, where
$\mathrm i^2=-1$. Set
\begin{align}
 I(t)&=\int_{-1}^{1}e(tz^3)\dd z,&
 J(t)&=\int_{-1}^1 I(tw)\dd w,\notag\\
 \sigma_\infty&=\int_{\R}J(t)^7\dd t,&
 \CP&=\frac{\sigma_\infty}{4\zeta(6)\zeta(7)}. \label{eq:CP}
\end{align}
Consider the two limiting densities
\begin{equation}\label{eq:AD}
 A(S)=\lim_{T\to\infty}\frac{M(S,T)}T,\qquad
 D(T)=\lim_{S\to\infty}\frac{M(S,T)}S .
\end{equation}

\begin{theorem}\label{th:main}
Both limits in \eqref{eq:AD} exist. Put
\begin{equation}\label{eq:C1}
 C_1=\CP+\int_1^\infty\frac{A(t)+D(t)-2\CP t}{t^2}\dd t .
\end{equation}
For every $\eps>0$, as $B\to\infty$,
\begin{equation}\label{eq:main}
 N(B)=\CP B\log B+C_1B+O_\eps(B^{1-1/62+\eps}).
\end{equation}
The integrals defining $\sigma_\infty$ and $C_1$ converge
absolutely. The number $\CP$ is positive and equals Peyre's
constant for $H$. The same asymptotic formula, with both
coefficients unchanged, holds if we also require
$\sum_{i\in E}x_i y_i^3\ne0$ for every nonempty proper subset
$E$ of $\{1,\ldots,7\}$.
\end{theorem}

Proposition~\ref{pr:two} expresses $A(S)$ and $D(T)$ as nonnegative
sums. Proposition~\ref{pr:proper} bounds the contribution of vanishing
subsums, and Corollary~\ref{cor:zeta} describes the height zeta function.

\noindent\emph{Remark.}
We do not seek the optimal error term in \eqref{eq:main}.
It would be interesting to determine how far the saving of $1/62$
can be improved.

\subsection{Earlier results}

Batyrev and Tschinkel \cite{BT96,BT98} showed that special fibres
of a diagonal cubic surface bundle can change the predicted order
of growth. For later work on their example see \cite{FLS,Gao}.
In \eqref{eq:V} every smooth cubic fibre has geometric Picard
group generated by its hyperplane class
\cite[Exp.~XII, Cor.~3.7]{SGA}. The coordinate fibres still
require care, as the example above shows.

Dehnert \cite[Theorems~1 and~2]{Dehnert} studied the eight-term
analogue with arbitrary fixed nonzero integral coefficients. On
the open set where all coordinates are nonzero he obtained a
main term of order $B\log B$ with relative error
$O((\log\log B)^{-\delta})$ for some $\delta>0$. His rectangular
asymptotic, with $X$ and $Y$ bounding the two maximum norms,
assumes
\[
 X\ge(\log Y)^{12},\qquad Y^3\ge X^{1-\delta}
\]
for a sufficiently small positive $\delta$. The range of small
$X$ is treated separately in \cite[\S4.1]{Dehnert}.

For seven terms with unit coefficients, a sixth moment estimate
leaves one factor to estimate pointwise. On our minor arcs
the bound $O_\eps(XY^{3/4+\eps})$ for this factor is sharp up to
$Y^\eps$. We obtain an asymptotic as $Y\to\infty$ uniformly for
$X\ge1$. Keeping the dependence of the leading coefficient on $X$
accounts for the contribution of bounded coefficient ranges to
the term of order $B$.

For other applications of the two projections see
Spencer \cite{Spencer} on bilinear hypersurfaces and
Browning and Heath-Brown \cite{BHB}, Wang \cite{Wang} and
Zhao \cite{ZhaoQuad} on quadric bundles. The diagonal forms in
Blomer and Br\"udern \cite[Theorem~1.1]{BB} have equal degrees
in the two blocks. Schindler \cite[Theorems~1.1 and~1.2]{Schindler}
requires both degrees to be at least two. For bidegree $(1,3)$
we verify the hypotheses of her abstract summation theorem in
Section~\ref{sec:schindler}, then sum directly to obtain
\eqref{eq:C1} and the explicit saving in \eqref{eq:main}.

\subsection{Uniformity in the coefficient interval}

For real $X,Y\ge1$ let
\[
 R(X,Y)=\#\big\{(\bx,\by)\in\Z^7\times\Z^7:G(\bx,\by)=0,\
 0<|x_j|\le X,\ 0<|y_j|\le Y\ (1\le j\le 7)\big\}.
\]
\begin{theorem}\label{th:box}
The function $\CC$ defined in \eqref{eq:series} satisfies
$0<\inf_{X\ge1}\CC(X)\le\sup_{X\ge1}\CC(X)<\infty$.
For every $\eps>0$, uniformly for $X,Y\ge1$,
\begin{align}
 R(X,Y)&=X^6Y^4\big(\CC(X)+O_\eps(Y^{-1/4+\eps})\big),\label{eq:box}\\
 \CC(X)&=\frac{\zeta(4)}{\zeta(7)}\sigma_\infty
       +O(X^{-1/4}).\label{eq:limit}
\end{align}
\end{theorem}

Fixing $Y$ and letting $X$ grow can change the leading coefficient
(Section~\ref{sec:projections}). On $X^6Y^4=B$, replacing $\CC(X)$
by its limit costs $O(BX^{-1/4})$. This can be of order $B$ for
bounded $X$, since $X^6\CC(X)$ is constant between successive
integers. We therefore retain $\CC(X)$ in the calculation of $C_1$.

\subsection{From a moment estimate to the height count}

Write $\T=\R/\Z$ with Lebesgue measure of mass one. Put
\[
 f_Y(\alpha)=\sum_{1\le j\le Y}e(\alpha j^3)
 \qquad(\alpha\in\T,\ Y\ge1).
\]
The next proposition separates the moment estimate from the counting argument.

\begin{proposition}\label{pr:transfer}
Let $p,\theta$ be real with $6\le p<7$ and $0\le\theta<(7-p)/4$.
Suppose that for every $\eps>0$,
\begin{equation}\label{eq:moment}
 \int_{\T}|f_Y(\alpha)|^p\dd\alpha
 \ll_{p,\theta,\eps}Y^{p-3+\theta+\eps}
 \qquad(Y\ge1).
\end{equation}
Choose $\rho$ and define $\eta(\rho)$ by
\begin{equation}\label{eq:rho}
 0<\rho<\frac{7-p}{4}-\theta,
 \qquad \eta(\rho)=\frac{\rho}{14+6\rho}.
\end{equation}
Then the limits in \eqref{eq:AD} exist and
\begin{align*}
 R(X,Y)&=X^6Y^4\big(\CC(X)+O(Y^{-\rho})\big)
      &&(X,Y\ge1),\\
 N(B)&=\CP B\log B+C_1B+O(B^{1-\eta(\rho)})
      &&(B\to\infty).
\end{align*}
The height formula also holds after removing the points with
a vanishing proper subsum. The function $\CC$ and the constants
$\CP,C_1$ are as in Theorems~\ref{th:box} and~\ref{th:main}.
\end{proposition}

By Lemma~\ref{lem:six}, \eqref{eq:moment} holds with
$(p,\theta)=(6,0)$, so $\eta(\rho)\to1/62$ as $\rho\uparrow1/4$.
The fixed loss in \eqref{eq:K} gives $(p,\theta)=(6,1/1000)$.
In this case $\rho=14/57<249/1000$ gives an error $O(B^{1-1/63})$,
but the range in \eqref{eq:rho} stops short of $1/4$.

At the shortest coefficient range, the rectangle theorem counts
signed representations of zero by seven nonzero cubes. Let
$\mathbf1=(1,\ldots,1)\in\Z^7$.
\begin{corollary}\label{cor:unit}
For every $\eps>0$ and all $Y\ge1$,
\begin{align*}
 R_7^\pm(Y)
 &:=\#\Big\{\mathbf z\in\Z^7:
     \sum_{i=1}^7z_i^3=0,\quad 0<|z_i|\le Y\ (1\le i\le7)\Big\}\\
 &=\frac{\CC(1)}{2^7}Y^4+O_\eps(Y^{15/4+\eps}).
\end{align*}
The leading coefficient equals
$\mathfrak J(\mathbf1)\mathfrak S(\mathbf1)>0$, the product
of the real and finite densities defined in
Section~\ref{sec:positive}.
\end{corollary}

\begin{proof}
For each of the $2^7$ choices $x_i=\pm1$, the substitution
$z_i=x_i y_i$ is a bijection. Thus $R(1,Y)=2^7R_7^\pm(Y)$.
Apply \eqref{eq:box}. The same sign changes preserve every
local density, so \eqref{eq:fibres} gives the asserted product.
Its positivity follows from Proposition~\ref{pr:pos}.
\end{proof}

\subsection{Outline of the proof}

Section~\ref{sec:peyre} computes Peyre's constant.
Section~\ref{sec:moment} bounds the mixed sixth moment by
$O_\eps(X^5Y^{3+\eps})$. In Section~\ref{sec:box} a rational
approximation to $\alpha$ counts exceptional dilates, while
approximations to $x\alpha$ bound their contributions. The major
arcs give $\CC(X)$. In Section~\ref{sec:average} the absolute
seventh moment controls short vectors on the hyperplane fibres.
Section~\ref{sec:height} uses these fibres for small $v(P)$ and
rectangles for large $v(P)$.

\emph{Notation.} Summation indices are integers and divisors are positive
unless specified otherwise. The value of $\eps>0$ may vary.
Implied constants may depend on subscripts and, in
Proposition~\ref{pr:transfer}, on $p,\theta,\rho$ and the
constants in \eqref{eq:moment}.

\section{The Manin--Peyre constant}\label{sec:peyre}

We compute the local masses for the maximum norms. The resulting
formulae agree with \cite[Lemmas~3.1 and~3.2]{Schindler} for height
exponents $6$ and $4$. We derive them directly in bidegree $(1,3)$.

\subsection{The geometry of the two projections}

Write $\mathcal O(a,b)$ for the line bundle of bidegree $(a,b)$
on $\PP^6\times\PP^6$ and $\mathcal O_V(a,b)$ for its restriction.
Over the second factor $V$ parametrises lines in the kernel
of the map given on local sections $s_j$ by
\[
 \mathcal O_{\PP^6}^{\oplus 7}\longrightarrow\mathcal O_{\PP^6}(3),
 \qquad (s_j)_{j=1}^7\longmapsto\sum_{j=1}^7 s_jy_j^3 .
\]
This is surjective over $\Z$ since the $y_j$ have no common
projective zero. The resulting $\PP^5$-bundle
$\mathcal V$ over $\PP^6_{\Z}$ is a smooth proper model of $V$
of relative dimension eleven, even in characteristic three.
On $y_7\ne0$ we can solve for $x_7$, giving the product of affine
six-space and $\PP^5$. Thus $V$ is geometrically integral and
rational. The affine space obtained by also requiring $x_1\ne0$
is dense at every completion by smoothness, so $V$ satisfies
weak approximation.

Let $L_x,L_y$ be the two hyperplane classes on $V$ and $K_V$ its
canonical class. Write $\overline V$ for the base change to an
algebraic closure of $\Q$, and $\Pic,\Br$ for the Picard and Brauer
groups. The projective bundle formula gives the Picard group
over both $\Q$ and $\overline{\Q}$, with relative hyperplane
class $L_x$. See also \cite[Theorem~2.4]{Schindler} over
$\mathbb C$. Since $V$ is a smooth ample hypersurface of dimension
eleven, adjunction and \cite[Proposition~2.6]{Schindler} give
\begin{align*}
 -K_V&=6L_x+4L_y,\\
 \Pic(V)&=\Pic(\overline V)=\Z L_x\oplus\Z L_y,\qquad
 \Br(V)=\Br(\Q).
\end{align*}
The bundle structure gives $H^i(V,\mathcal O_V)=0$ for $i>0$.
Thus $V$ has split Picard group and $-K_V$ is ample.
The maximum norms at every place give the stated height since
each primitive vector has $p$-adic maximum norm one at every prime.
A nonzero section of $\mathcal O_V(a,b)$ restricts nontrivially
to both generic fibres. On the generic hyperplane it is a section
of $\mathcal O(a)$, so $a\ge0$. On the generic cubic fibre it
is a section of $\mathcal O(b)$, so $b\ge0$ by ampleness of the
hyperplane class. The two hyperplane classes are effective. Hence
the effective cone is the first quadrant.

We use Peyre's normalisation \cite[\S2]{Peyre}, separating the
cohomological factor as in \cite[(3.1)]{Schindler}.
Write $\alpha(V)$ for the normalised volume of the dual effective
cone, $\beta(V)$ for the order of the first Galois cohomology
group of $\Pic(\overline V)$ and $\tau_H(V)$ for the Tamagawa mass.
The Brauer--Manin condition is vacuous. With $r,s$ the dual
coordinates to $L_x,L_y$,
\[
 \alpha(V)=2\operatorname{area}\{r,s\ge0:6r+4s\le1\}
           =\frac1{24},\qquad
 \beta(V)=1 .
\]
The Artin factor in the complex variable $s$ is $\zeta(s)^2$, with
leading Laurent coefficient one at $s=1$. Denote the local masses
before convergence factors by
$\omega_\infty$ at the real place and $\omega_p$ at each prime $p$.
By weak approximation we use the full adelic space, so
\[
 \tau_H(V)=\omega_\infty\prod_p(1-p^{-1})^2\omega_p .
\]

\subsection{Finite places}
Let $\mathbb F_p$ be the field with $p$ elements. Integral
adjunction gives the model metric and properness gives
$\mathcal V(\Z_p)=V(\Q_p)$, where $\Z_p$ and $\Q_p$ denote
the ring of $p$-adic integers and its fraction field. By smooth reduction
\cite[Corollary~2.15]{Salberger}, with residue level one and
Haar mass one for $\Z_p$, the bundle description yields
\begin{align*}
 (1-p^{-1})^2\omega_p
 &=(1-p^{-1})^2\frac{\#\mathcal V(\mathbb F_p)}{p^{11}}\\
 &=(1-p^{-1})^2
 \frac{\#\PP^6(\mathbb F_p)\,\#\PP^5(\mathbb F_p)}{p^{11}}
 =(1-p^{-7})(1-p^{-6}).
\end{align*}
For later comparison define, for every integer $q\ge1$,
\[
 \nu(q)=\#\{r\bmod q:q\mid r^3\},\qquad
 \varphi(q)=\#\{r\bmod q:\gcd(r,q)=1\}.
\]
Both functions are multiplicative by the Chinese remainder theorem.
We sum over complete residue systems, including the unique residue
for $q=1$. The affine density at $p$ is obtained by counting
solutions modulo $p^k$ for integers $k\ge1$. Orthogonality gives
\begin{align}
 &p^{-13k}\#\big\{(\bx,\by)\bmod p^k:
       G(\bx,\by)\equiv0\pmod{p^k}\big\} \notag\\
 &\qquad=\sum_{a\bmod p^k}
 \left(p^{-2k}\sum_{x,y\bmod p^k}e(axy^3/p^k)\right)^7
 =\sum_{i=0}^k\varphi(p^i)
           \left(\frac{\nu(p^i)}{p^i}\right)^7 .
 \label{eq:congruence}
\end{align}
Indeed, reducing $a/p^k$ to denominator $p^i$ and summing over
$x$ imposes $p^i\mid y^3$. The class $a=0$ contributes one.
For $j\ge1$ and $i=3j-2,3j-1,3j$, we have
$\nu(p^i)/p^i=p^{-j}$. The limit of \eqref{eq:congruence}
as $k\to\infty$ is therefore the local factor
\begin{equation}\label{eq:pDensity}
 \sigma_p=1+\sum_{j=1}^\infty(p^{3j}-p^{3j-3})p^{-7j}
   =\frac{1-p^{-7}}{1-p^{-4}} .
\end{equation}
Thus $\prod_p\sigma_p=\zeta(4)/\zeta(7)$ and
\begin{equation}\label{eq:local}
 (1-p^{-1})^2\omega_p
   =(1-p^{-6})(1-p^{-4})\sigma_p .
\end{equation}
One can check the normalisation directly modulo $p^k$. There are
$p^{7k}(1-p^{-7})$ choices for $\by$ nonzero modulo $p$. A unit
$y_j$ determines $x_j$ from the other six coordinates, which
must be nonzero as a vector modulo $p$. This leaves
$p^{6k}(1-p^{-6})$ choices, giving the same normalised mass.

\subsection{The real place}

For $\by\in(\R\setminus\{0\})^7$ take the least $j$ such that
$|y_j|=\norm{\by}_\infty$. Write $\vol$ for Euclidean volume.
For $\mathbf z=(z_i)_{i\ne j}\in\R^6$ put
\begin{align*}
 m&=|y_j|^3,\qquad \ell_{\by}(\mathbf z)=\sum_{i\ne j}y_i^3z_i,\\
 \Omega_{\by}&=\{\mathbf z\in\R^6:0<|z_i|\le1\ (i\ne j),\
                       0<|\ell_{\by}(\mathbf z)|\le m\}.
\end{align*}

\begin{lemma}\label{lem:slice}
The integral defining $\sigma_\infty$ converges absolutely.
Put $w(\by)=0$ if some $y_i=0$ and otherwise set
$w(\by)=\vol(\Omega_{\by})/\norm{\by}_\infty^3$. Then
\begin{equation}\label{eq:slice}
 \sigma_\infty=\int_{[-1,1]^7}w(\by)\dd\by>0.
\end{equation}
\end{lemma}

\begin{proof}
Apply \cite[Theorem~7.3]{Vaughan} on $[0,1]$ to the cubic phase
with zero lower coefficients. Adding the conjugate gives
\[
 |I(t)|\ll (1+|t|)^{-1/3},\qquad
 |J(t)|\ll\int_0^1(1+|t|u)^{-1/3}\dd u\ll(1+|t|)^{-1/3}.
\]
In particular $J^7$ is integrable. For fixed $\by$ as above the
image of Lebesgue measure on $[-1,1]^7$ under
$\bx\mapsto G(\bx,\by)$ has a continuous density, a convolution of
seven interval densities. Eliminating $x_j$ shows that its value
at zero is $w(\by)$ and that it is bounded at every level by
$2^6\norm{\by}_\infty^{-3}$. The excluded hyperplanes have
measure zero. The box $|x_i|<1/7$ for $i\ne j$ yields $|x_j|<1$,
so $w(\by)>0$.

The integral of the bound over $\norm{\by}_\infty\le\eta$ is
$O(\eta^4)$ for $0<\eta\le1$. By dominated convergence the image
of Lebesgue measure on $[-1,1]^{14}$ under
$G$ has a density continuous at zero. Its Fourier transform, with
the convention $e(tG)$, is $J(t)^7$. Fourier inversion proves
\eqref{eq:slice}.
\end{proof}

\begin{proposition}\label{pr:peyre}
Peyre's constant for $H$ is the number $\CP$ in \eqref{eq:CP}.
\end{proposition}
\begin{proof}
On $G=0$ the density in \eqref{eq:slice} integrates the measure
\[
 \mathrm d\omega=
 \frac{\prod_{\ell\ne j}\mathrm d x_\ell\prod_\ell\mathrm d y_\ell}{|y_j|^3}
 \qquad (|y_j|=\norm{\by}_\infty>0).
\]
The preceding bound permits us to discard $\by=0$. The set
$\bx=0$ and ties for either maximum are null, being proper
algebraic subsets of the smooth locus. We may eliminate any
$x_k$ with $y_k\ne0$ instead of $x_j$, since replacing the free
coordinate $x_k$ by $x_j$ has absolute Jacobian $|y_k/y_j|^3$.

On the region $|x_i|=\norm{\bx}_\infty$, put
\[
 r=x_i,\quad s=y_j,\quad \bx=r\mathbf a,\quad
 \by=s\mathbf b,\qquad a_i=b_j=1.
\]
Choose $k\ne i$ maximising $|b_k|$. If $i\ne j$ then $|b_k|=1$.
If $i=j$ then $G(\mathbf a,\mathbf b)=0$ implies $1\le6|b_k|^3$.
After elimination of $x_k$ the change of free variables has
absolute Jacobian $|r|^5|s|^6$, so
\[
 \mathrm d\omega=|r|^5|s|^3\dd r\dd s\,
 \frac{\prod_{\ell\ne i,k}\mathrm d a_\ell
       \prod_{\ell\ne j}\mathrm d b_\ell}{|b_k|^3}.
\]
By adjunction the quotient is the local anticanonical measure.
Indeed the residue form has denominator
$|\partial G(\mathbf a,\mathbf b)/\partial a_k|=|b_k|^3$.
Its dual corresponds up to sign to the local anticanonical frame
$x_i^6 y_j^4$, of norm one on this region.
Summing the charts and integrating both signed radial variables gives
\[
 \sigma_\infty=\omega_\infty
   \int_{-1}^1 |r|^5\dd r\int_{-1}^1 |s|^3\dd s
 =\frac{\omega_\infty}{6} .
\]
Combining this with \eqref{eq:local} gives
\begin{align*}
 \alpha(V)\beta(V)\tau_H(V)
 &=\frac{\sigma_\infty}{4}
      \prod_p(1-p^{-6})(1-p^{-4})\sigma_p\\
 &=\frac{\sigma_\infty\prod_p\sigma_p}{4\zeta(6)\zeta(4)}
  =\frac{\sigma_\infty}{4\zeta(6)\zeta(7)}=\CP .
 \qedhere
\end{align*}
\end{proof}

\section{Cubic moments and the coefficient average}\label{sec:moment}

For $\alpha\in\T$ put $\norm{\alpha}_\T=\min_{j\in\Z}|\alpha-j|$,
using any real representative. Summing over both signs gives
\begin{equation}\label{eq:F}
 F(\alpha)=\sum_{0<|x|\le X}\ \sum_{0<|y|\le Y}e(\alpha xy^3)
      =4\operatorname{Re}\sum_{1\le x\le X} f_Y(x\alpha).
\end{equation}
Orthogonality gives
\begin{equation}\label{eq:orth}
 R(X,Y)=\int_{\T} F(\alpha)^7\dd\alpha .
\end{equation}

\subsection{The arithmetic input}

\begin{lemma}\label{lem:six}
For every $\eps>0$ and all $Y\ge1$ we have
\begin{equation}\label{eq:six}
 \int_{\T}|f_Y(\alpha)|^6\dd\alpha\ll_\eps Y^{3+\eps}.
\end{equation}
In particular,
\begin{equation}\tag{K}\label{eq:K}
 \int_{\T}|f_Y(\alpha)|^6\dd\alpha\ll Y^{3+1/1000}.
\end{equation}
\end{lemma}

\begin{proof}
For $Y\ge2$ we invoke Li and Zhai \cite[Theorem~3, (1.8)]{LZ}
with $P=\lfloor Y\rfloor$ and all coefficients equal to one.
For $1\le Y<2$ the integral is one. Setting $\eps=1/1000$
in \eqref{eq:six} gives \eqref{eq:K}.
\end{proof}

We use version~2 of the preprint \cite{LZ}. Its Proposition~7.1
specialises the finite obstruction theorem \cite[Theorem~2.1]{ABC}.
Theorems~\ref{th:main} and~\ref{th:box} use \eqref{eq:six},
while the proof of Proposition~\ref{pr:transfer} requires only
the moment hypothesis \eqref{eq:moment}.

\subsection{A mean value inequality for dilates}

Each integer dilation $x\ne0$ preserves Haar measure on $\T$.
The triangle inequality in \eqref{eq:F} costs $X^6$ in the sixth
moment. A row sum estimate reduces this to $X^5$. For the related
matrix with entries $\gcd(j,m)/\sqrt{jm}$ see
\cite[Theorems~1 and~5]{ABS}.

\begin{lemma}
Let $L\ge1$ be an integer and $g$ a trigonometric polynomial
with frequencies in $\{1,\ldots,L\}$. For $2\le p<\infty$,
\begin{equation}\label{eq:dilate}
 \int_{\T}\left|\sum_{1\le x\le X}g(x\alpha)\right|^p\dd\alpha
 \ll_{p,\eps}X^{p-1}L^\eps\int_{\T}|g(\alpha)|^p\dd\alpha .
\end{equation}
\end{lemma}

\begin{proof}
Let $\norm{\cdot}_p$ be the usual $L^p(\T)$ norm, including the
essential supremum for $p=\infty$. Write $\norm{\cdot}_{p\to p}$
for the associated operator norm. For an integrable function
$h$ on $\T$ and $1\le j\le L$ put
\[
 c_j=\int_\T h(\alpha)e(-j\alpha)\dd\alpha,\qquad
 \mathcal T h(\alpha)=\sum_{1\le x\le X}\sum_{j=1}^{L}c_je(jx\alpha).
\]
Use a bar for complex conjugation. For $h\in L^2(\T)$, counting integer pairs
$1\le x,y\le X$ with $jx=my$ gives
\[
 \norm{\mathcal T h}_2^2=
 \sum_{j,m=1}^{L}c_j\overline{c_m}
 \left\lfloor\frac{X\gcd(j,m)}{\max(j,m)}\right\rfloor .
\]
For each $j$ the sum of the floor factors in its row, divided by
$X$, is at most
\[
 \sum_{m=1}^{L}\frac{\gcd(j,m)}{\max(j,m)}
 \le\sum_{d\mid j}\sum_{1\le k\le L/d}\frac1k
 \ll_\eps L^\eps ,
\]
by grouping $m=dk$ according to $d=\gcd(j,m)$, using the
divisor bound $\sum_{d\mid j}1\ll_\eps j^{\eps/2}$ and absorbing
$1+\log L\ll_\eps L^{\eps/2}$.
Symmetry, $2|c_jc_m|\le |c_j|^2+|c_m|^2$
and Parseval's identity give the first of the bounds
\begin{align*}
 \norm{\mathcal T}_{2\to2}^2&\ll_\eps XL^\eps,\\
 \norm{\mathcal T}_{\infty\to\infty}
 &\le X\int_{\T}\left|\sum_{j=1}^L e(j\alpha)\right|\dd\alpha
 \le X\int_{\T}\min\big\{L,(2\norm{\alpha}_\T)^{-1}\big\}\dd\alpha
 =X(1+\log L).
\end{align*}
This proves the case $p=2$. For $2<p<\infty$ use Riesz--Thorin
\cite[Theorem~1.3.4]{Grafakos} with parameter $1-2/p$ to obtain
\[
 \norm{\mathcal T}_{p\to p}^{p}
 \le\norm{\mathcal T}_{2\to2}^{2}\norm{\mathcal T}_{\infty\to\infty}^{p-2}
 \ll_{p,\eps} X^{p-1}L^\eps .
\]
Here we used the $L^2$ bound with $\eps/2$ and absorbed
$(1+\log L)^{p-2}\ll_{p,\eps}L^{\eps/2}$.
For $h=g$ the inner Fourier sum is $g(x\alpha)$.
\end{proof}

For $2\le p<\infty$ and $\eps>0$, take $g=f_Y$ and
$L=\lfloor Y\rfloor^3$ in \eqref{eq:dilate}, with $\eps/3$ in
place of $\eps$. Then
\begin{equation}\label{eq:mixed}
 \int_\T |F|^p\dd\alpha
 \ll_{p,\eps} X^{p-1}Y^\eps \int_\T |f_Y|^p\dd\alpha .
\end{equation}
In particular, \eqref{eq:six} gives, after rescaling $\eps$,
\[
 \int_\T |F|^6\dd\alpha\ll_\eps X^5 Y^{3+\eps}.
\]
The absence of an $X^\eps$ loss is essential for uniformity in $X$.
By comparison, interpolation of Hua's fourth and eighth moments
\cite[Lemma~2.5]{Vaughan} gives $\int_\T |f_Y|^7\dd\alpha
\ll_\eps Y^{17/4+\eps}$, leading only to
$R(X,Y)\ll_\eps X^6Y^{17/4+\eps}$ via \eqref{eq:mixed}.

\section{Uniform counting in rectangles}\label{sec:box}

We prove the rectangle assertion of Proposition~\ref{pr:transfer},
assuming \eqref{eq:moment} and \eqref{eq:rho}. Only the last
step of Lemma~\ref{lem:minor} uses the moment hypothesis.
For sufficiently large $Y$ put $Q=Y^{3/4}$. A star on a sum or union
over residues $a\bmod q$ restricts it to $\gcd(a,q)=1$. Write
\[
 \mathfrak M(q,a)=
 \left\{\alpha\in\T:
 \norm{\alpha-a/q}_\T\le\frac{Q}{qXY^3}\right\},\qquad
 \mathfrak M=\bigcup_{q\le Q}\ \bigcup_{a\bmod q}^{*}
                  \mathfrak M(q,a),\qquad
 \mathfrak m=\T\setminus\mathfrak M .
\]
Here and below, $q$ runs over positive integers. Two distinct
centres of denominators $q,r$ have distance at least $1/(qr)$.
The arcs are disjoint since $Q(q+r)\le2Q^2<XY^3$.

For $q\ge1$, $a,b\in\Z$ and $t\in\R$, put
\begin{subequations}
\begin{equation}\label{eq:W}
 S_3(q,b)=\sum_{r=0}^{q-1}e(br^3/q),\qquad
 W_X(q,a;t)=\frac1X\sum_{0<|x|\le X}\frac{S_3(q,ax)}q I(tx/X).
\end{equation}
For integers $b\ge1$ and $c$ and any real $\gamma$, we have
\begin{equation}\label{eq:approx}
 \sum_{0<|y|\le Y} e\big((c/b+\gamma)y^3\big)
 =Y\frac{S_3(b,c)}b I(Y^3\gamma)+O\big(b(1+Y^3|\gamma|)\big).
\end{equation}
\end{subequations}
Indeed, the count in any residue class modulo $b$ differs from
the interval length divided by $b$ by $O(1)$. Apply partial
summation in each class, using the total variation $O(Y^3|\gamma|)$
of $e(\gamma y^3)$ on $[-Y,Y]$, and omit $y=0$. This works even
when $b$ and $c$ have a common factor.

\subsection{Minor arcs}

\begin{lemma}\label{lem:minor}
Uniformly for $X\ge1$ and every $\eps>0$,
\[
 \sup_{\alpha\in\mathfrak m}|F(\alpha)|\ll_\eps XY^{3/4+\eps}.
\]
Under \eqref{eq:moment} and \eqref{eq:rho} we also have
$\int_{\mathfrak m}|F(\alpha)|^7\dd\alpha\ll X^6Y^{4-\rho}$.
\end{lemma}

\begin{proof}
Fix $\alpha\in\mathfrak m$. We first count the dilates $x\alpha$
close to a rational of small denominator. For $1\le D\le Q$ we claim
\[
 E(D):=\#\{x\in\Z:1\le x\le X,\ \norm{bx\alpha}_{\T}\le D/Y^3
        \text{ for some integer }1\le b\le D\}\ll_\eps XDY^\eps/Q .
\]
By Dirichlet's theorem \cite[Lemma~2.1]{Vaughan} choose a reduced
$a/q$ with $q\le XY^{3/2}$ and $\delta=|q\alpha-a|\le(XY^{3/2})^{-1}$.
For each admissible pair $b,x$, take $c\in\Z$ with
$|bx\alpha-c|\le D/Y^3$. Then
\[
 |abx/q-c|\le D/Y^3+bx\delta/q
 \le D/Y^3+D/(qY^{3/2})=:\lambda .
\]
Write $\tau(q)$ for the number of positive divisors of $q$. We use
\[
 \sum_{b\le D}\gcd(b,q)\le D\tau(q),\qquad
 \sum_{b\le D}\frac{\gcd(b,q)}b\le(1+\log D)\tau(q),
\]
both obtained by bounding $\gcd(b,q)$ by $\sum_{d\mid b,\,d\mid q}d$.

If $q\ge Q$, fix $b$ and set $d_b=q/\gcd(b,q)$. In each period
of length $d_b$, the fractions $abx/q$ modulo one run through
the multiples of $1/d_b$ once. The zero class accounts for
$\lfloor X/d_b\rfloor$ integers $x$. At most $2\lfloor\lambda d_b\rfloor$
other classes qualify, with at most $1+X/d_b$ integers each. Thus
\begin{align*}
 E(D)&\le\sum_{b\le D}\big(X/d_b+2\lambda(d_b+X)\big)
 \ll XD\tau(q)/q+D\lambda(X+q),\\
 D\lambda(X+q)&=D^2\left(\frac X{Y^3}+\frac q{Y^3}
           +\frac X{qY^{3/2}}+\frac1{Y^{3/2}}\right)\ll XD^2Y^{-3/2}.
\end{align*}
Here $q\le XY^{3/2}$ and $X\ge1$ give the last inequality.
Since $DY^{-3/2}\le Q^{-1}$ and $\tau(q)/q\ll_\eps Q^{-1+\eps}$
for $0<\eps<1$, the claim follows uniformly in $X$.

If $q<Q$, then $q\lambda\le D(Q/Y^3+Y^{-3/2})\le Y^{-3/2}+Y^{-3/4}<1$.
Thus $abx=qc$, so $q\mid bx$ and $bx\delta\le qD/Y^3$.
Now $\alpha\notin\mathfrak M(q,a)$ gives $\delta>Q/(XY^3)$.
Counting positive multiples of $q/\gcd(b,q)$ up to
$qD/(bY^3\delta)$ gives
\[
 E(D)\le \frac D{Y^3\delta}\sum_{b\le D}\frac{\gcd(b,q)}b
 \ll_\eps XDY^\eps/Q ,
\]
since $q<Q$ and $(1+\log D)\tau(q)\ll_\eps Y^\eps$.

Apply Dirichlet's theorem again, now to each $x\alpha$ with
$1\le x\le X$. Choose a reduced $c/b$ with
$b\le Y^{3/2}$ and $|bx\alpha-c|\le Y^{-3/2}$. Put
\[
 \gamma=x\alpha-c/b,\qquad
 U_x=b(1+Y^3|\gamma|)=b+Y^3|bx\alpha-c|\le 2Y^{3/2}.
\]
Here coprimality allows us to use Vaughan's sharper approximation
\cite[Theorem~4.1, (4.13)]{Vaughan}, in the integral form
\cite[(1.9)]{VaughanI}. For any $h>0$ it gives
\[
 f_Y(x\alpha)=\frac{S_3(b,c)}b\int_0^Y e(\gamma t^3)\dd t
                +O_h\big(b^h U_x^{1/2}\big).
\]
We may first use $\lfloor Y\rfloor$ in this formula and then
extend the integral to $Y$ at a cost of at most one.
By \cite[Theorems~4.2 and~7.3]{Vaughan},
\[
 |f_Y(x\alpha)|\ll_h b^h\big(YU_x^{-1/3}+U_x^{1/2}\big)
   \ll_\eps Y^\eps\big(YU_x^{-1/3}+Y^{3/4}\big),
\]
where $h=2\eps/3$ in the last step.

If $U_x\le D$ then $b\le D$ and $|bx\alpha-c|\le D/Y^3$.
Thus $E(D)$ bounds the number of such $x$. Splitting at $Q$ and
using intervals $(D/2,D]$ with $D=2^{-j}Q\ge1$, $j\ge0$, gives
\[
 \sum_{1\le x\le X}U_x^{-1/3}
 \ll XQ^{-1/3}+\sum_D D^{-1/3}E(D)
 \ll_\eps XQ^{-1/3}+\frac{XY^\eps}{Q}\sum_D D^{2/3}
 \ll_\eps XY^\eps Q^{-1/3}.
\]
Since $YQ^{-1/3}=Y^{3/4}$, \eqref{eq:F} gives
$|F(\alpha)|\ll_\eps XY^{3/4+2\eps}$. Replacing $\eps$ by $\eps/2$
proves the first assertion.

Finally choose $0<3\eps<(7-p)/4-\theta-\rho$. By
\eqref{eq:mixed} and \eqref{eq:moment},
\begin{align*}
 \int_{\mathfrak m}|F|^7\dd\alpha
 &\le\big(\sup_{\mathfrak m}|F|\big)^{7-p}\int_\T |F|^p\dd\alpha\\
 &\ll (XY^{3/4+\eps})^{7-p}X^{p-1}Y^{p-3+\theta+2\eps}\\
 &=X^6Y^{4-(7-p)/4+\theta+(9-p)\eps}
 \le X^6Y^{4-\rho},
\end{align*}
as $9-p\le3$.
\end{proof}

Take $X=1$, $q=2^{3k}$ and $Y=2^{4k-1}$ for positive integers $k$.
Since $q>Q$ and $qQ<Y^3$, the distance from $1/q$ to any reduced
fraction of denominator $r\le Q$ is at least $1/(qr)>Q/(rY^3)$
on $\T$. Thus $1/q\in\mathfrak m$. In $S_3(q,1)$ the odd residues
cancel in pairs $n,n+q/2$, since $(n+q/2)^3-n^3\equiv q/2\pmod q$
for odd $n$. The even residues give $S_3(q,1)=4S_3(q/8,1)=4^k$
by induction. As $q\mid Y$,
\[
 |F(1/q)|=4(Y/q)S_3(q,1)=4Y\,2^{-k}\asymp Y^{3/4}.
\]

\subsection{Major arcs}

\begin{lemma}
For all $X\ge1$ and all reduced $a/q$,
\begin{equation}\label{eq:decay}
 |W_X(q,a;t)|\ll_\eps q^{-1/3+\eps}(1+|t|)^{-1/3}.
\end{equation}
\end{lemma}
\begin{proof}
For $x\ne0$, let $g=\gcd(q,x)$. Reduction modulo $q/g$ gives
$S_3(q,ax)=gS_3(q/g,ax/g)$. As $\gcd(q/g,ax/g)=1$,
\cite[Theorem~4.2]{Vaughan} and Lemma~\ref{lem:slice} give
\[
 q^{-1}|S_3(q,ax)|\ll_\eps q^{-1/3+\eps/2}\gcd(q,x)^{1/3},\qquad
 |I(t)|\ll(1+|t|)^{-1/3}.
\]
For the nonincreasing function $v_t(u)=(1+|t|u)^{-1/3}$ on $[0,1]$,
\begin{align*}
 \frac1X\sum_{1\le x\le X}\gcd(q,x)^{1/3}v_t(x/X)
 &\le\frac1X\sum_{d\mid q}d^{1/3}\sum_{1\le k\le X/d}v_t(dk/X)\\
 &\le\sum_{d\mid q}d^{-2/3}\int_0^1 v_t(u)\dd u
 \ll_\eps q^{\eps/2}(1+|t|)^{-1/3}.
\end{align*}
Substitute in \eqref{eq:W}.
\end{proof}

On $\mathfrak M(q,a)$ choose the lift $\alpha=a/q+\beta$ with
$|\beta|\le Q/(qXY^3)$ and set
\[
 t=XY^3\beta,\qquad U_q(t)=q(1+|t|).
\]
Then $|t|\le Q/q$ and $U_q(t)\le2Q$. In \eqref{eq:approx} take
$c=ax$, $b=q$ and $\gamma=x\beta$, so $Y^3|\gamma|\le|t|$.
Summing over $0<|x|\le X$ gives
\[
 \frac{F(\alpha)}{XY}=W_X(q,a;t)+O\big(U_q(t)/Y\big).
\]
The choice $Q=Y^{3/4}$ ensures $U_q(t)^{4/3}\ll Y$. Thus
\eqref{eq:decay} bounds both $|W_X|$ and $|F|/(XY)$ by
$O_\eps(q^\eps U_q(t)^{-1/3})$. Keeping this decay in six of
the seven factors gives
\[
 \left|\left(\frac{F(\alpha)}{XY}\right)^7-W_X(q,a;t)^7\right|
 \ll_\eps \frac{q^{6\eps}}{Y U_q(t)} .
\]
The same estimate holds for the difference of the seventh powers
of the absolute values. In the next two estimates choose $h>0$
with $21h/4<1/4-\rho$ and apply the bounds above with $\eps=h$.
Using $\dd\alpha=\dd t/(XY^3)$ and $\varphi(q)\le q$, the total
error divided by $(XY)^7/(XY^3)=X^6Y^4$ is
\[
 \ll_h \frac1Y\sum_{q\le Q}q^{6h}\log(1+Q/q)
 \ll_h Y^{-1}Q^{1+6h}=Y^{-1/4+9h/2}\le Y^{-\rho}.
\]
Here $\sum_{q\le Q}\log(1+Q/q)\ll Q$ by comparison with an integral.
Lemma~\ref{lem:minor} and \eqref{eq:orth} therefore give
\begin{equation}\label{eq:major}
 \frac{R(X,Y)}{X^6Y^4}=
 \sum_{q\le Q}\ \sum_{a\bmod q}^{*}
       \int_{-Q/q}^{Q/q}W_X(q,a;t)^7\dd t+O(Y^{-\rho}).
\end{equation}

\subsection{The discrete density and its limit}

Define
\begin{equation}\label{eq:series}
 \CC(X)=\sum_{q=1}^{\infty}\ \sum_{a\bmod q}^{*}
          \int_{\R} W_X(q,a;t)^7\dd t.
\end{equation}
With the same $h$, \eqref{eq:decay} gives
\[
 \sum_{a\bmod q}^{*}|W_X(q,a;t)|^7
 \ll_h q^{-4/3+7h}(1+|t|)^{-7/3}.
\]
Since $7h<1/3$, this proves absolute convergence and a uniform bound.
The tail omitted in \eqref{eq:major} is
\[
 \ll_h\sum_{q>Q} q^{-4/3+7h}
 +Q^{-4/3}\sum_{q\le Q}q^{7h}
 \ll_h Q^{-1/3+7h}=Y^{-1/4+21h/4}\le Y^{-\rho}.
\]
We conclude that
\begin{equation}\label{eq:boxrho}
 R(X,Y)=X^6Y^4\big(\CC(X)+O(Y^{-\rho})\big).
\end{equation}
For the absolute seventh moment we use the same major arc
approximation with $|W_X|^7$ and the preceding summable bound.
Together with Lemma~\ref{lem:minor} this gives
\begin{equation}\label{eq:absseven}
 \int_\T |F(\alpha)|^7\dd\alpha\ll X^6Y^4 .
\end{equation}
For bounded $Y$, orthogonality gives $\int_\T|F|^2\dd\alpha
\ll X$ by fixing the two $y$-coordinates and one $x$-coordinate.
Since $|F|\ll X$ in this case, \eqref{eq:absseven} and hence
\eqref{eq:boxrho} hold for all $X,Y\ge1$.

For each residue $b\bmod q$ and each reduced $a/q$,
summation by parts and orthogonality give
\begin{align*}
 \sum_{\substack{0<|x|\le X\\x\equiv b\bmod q}}I(tx/X)
 &=\frac Xq J(t)+O(1+|t|),&
 \frac1{q^2}\sum_{b\bmod q}S_3(q,ab)&=\frac{\nu(q)}q .
\end{align*}
Indeed $I(tu)$ has total variation $O(|t|)$ on $-1\le u\le1$,
and omitting $x=0$ costs at most two. The estimate for the average
of $\gcd(q,x)^{1/3}$ used in \eqref{eq:decay}, with $X=q$ and
$t=0$, gives
\[
 \sum_{b\bmod q}\frac{|S_3(q,ab)|}{q}
 \ll_\eps q^{-1/3+\eps/2}\sum_{b=1}^q\gcd(q,b)^{1/3}
 \ll_\eps q^{2/3+\eps}.
\]
Multiplying the residue class estimates by $S_3(q,ab)/(qX)$
and summing yields
\begin{equation}\label{eq:limitW}
 W_X(q,a;t)=\frac{\nu(q)}q J(t)
       +O_\eps\left(\frac{q^{2/3+\eps}(1+|t|)}{X}\right).
\end{equation}
Write $W=W_X(q,a;t)$ and $W_0=\nu(q)J(t)/q$. By passage to the
limit, $W_0$ also satisfies \eqref{eq:decay}. Factoring the
difference of seventh powers and using $|W-W_0|\le |W|+|W_0|$ gives
\begin{align*}
 \sum_{a\bmod q}^{*}|W^7-W_0^7|
 &\le 7\sum_{a\bmod q}^{*}(|W|+|W_0|)^{27/4}|W-W_0|^{1/4}\\
 &\ll_\eps X^{-1/4}q^{-13/12+7\eps}(1+|t|)^{-2},
\end{align*}
by \eqref{eq:decay} and \eqref{eq:limitW}. Fix $0<\eps<1/84$,
so that $-13/12+7\eps<-1$. Summing over $q$ and integrating over
$t$ yields
\[
 \CC(X)=\sigma_\infty\sum_{q=1}^\infty
 \varphi(q)\left(\frac{\nu(q)}q\right)^7+O(X^{-1/4}).
\]
The series is absolutely convergent and its summands are
multiplicative. By \eqref{eq:congruence} and \eqref{eq:pDensity}
it equals $\prod_p\sigma_p=\zeta(4)/\zeta(7)$.
This proves \eqref{eq:limit}.

\subsection{A uniform lower bound for the discrete density}\label{sec:positive}

The real integral and the complete sums in \eqref{eq:series}
need not be estimated from below term by term. We first separate
the coefficient vectors. This also gives a proof of positivity
which is independent of the sixth moment estimate.

\begin{proposition}\label{pr:pos}
The function $X^6\CC(X)$ is nondecreasing for $X\ge1$,
and $\inf_{X\ge1}\CC(X)>0$.
\end{proposition}

\begin{proof}
For an integral vector $\bx$ with no zero coordinate put
\begin{align*}
 \mathfrak J(\bx)&=\int_\R\prod_{i=1}^7 I(x_i t)\dd t,\\
 B_q(\bx)&=\sum_{a\bmod q}^{*}\prod_{i=1}^7\frac{S_3(q,ax_i)}q,
 \qquad \mathfrak S(\bx)=\sum_{q=1}^\infty B_q(\bx).
\end{align*}
The integrand is $O((1+|t|)^{-7/3})$. For fixed $\bx$, the
bound for $S_3$ in the proof of \eqref{eq:decay} gives
\[
 \sum_{a\bmod q}^{*}\prod_{i=1}^7\frac{|S_3(q,ax_i)|}{q}
 \ll_{\bx,\eps}q^{-4/3+\eps},
\]
since $\gcd(q,x_i)\le |x_i|$. Choosing $0<\eps<1/3$ gives
absolute convergence of both the integral and the series. Expanding \eqref{eq:series} and rescaling $t$ by $X$
gives the exact identity
\begin{equation}\label{eq:fibres}
 X^6\CC(X)=
 \sum_{\substack{\bx\in\Z^7\\0<|x_i|\le X\ (1\le i\le 7)}}
 \mathfrak J(\bx)\mathfrak S(\bx).
\end{equation}

By Fourier inversion $\mathfrak J(\bx)$ is the value at zero
of the continuous density of the image of Lebesgue measure on
$[-1,1]^7$ under $\by\mapsto G(\bx,\by)$, so it is nonnegative.
The Chinese remainder theorem makes $B_q(\bx)$ multiplicative
in $q$, since reduced additive characters of coprime moduli
combine bijectively. As in \eqref{eq:congruence}, orthogonality
and reduction to the exact denominator give
\[
 \sum_{j=0}^k B_{p^j}(\bx)
 =p^{-6k}
  \#\{\by\bmod p^k:G(\bx,\by)\equiv0\pmod{p^k}\}.
\]
Denote the limit as $k\to\infty$ by $\sigma_p(\bx)$. It follows
that
\[
 \mathfrak S(\bx)=\prod_p\sigma_p(\bx)\ge0,\qquad
 \sum_p|\sigma_p(\bx)-1|\le\sum_{q>1}|B_q(\bx)|<\infty .
\]
This proves monotonicity in \eqref{eq:fibres}.

For $X=1$ take $\bx=\mathbf1$ and $\mathbf c=(0,\ldots,0,1,-1)$.
The integral and residue sums use the full interval and all
residue classes, so the zeros in $\mathbf c$ are allowed.
At the interior zero $\mathbf c/2$ the derivative in $y_7$ is
$3/4$. Using $G$ as a local coordinate shows that
$\mathfrak J(\mathbf1)>0$.

For a prime $p$ and $k\ge3$, prescribe the first six
coordinates arbitrarily modulo $p^k$ subject to $y_i\equiv c_i
\pmod{p^3}$. With these coordinates fixed, $y_7=-1$ is a root
modulo $p^3$. Put $e_p=1$ for $p=3$ and $e_p=0$ otherwise.
For $r\ge3$ a unit root $z$ modulo $p^r$ can be replaced by
$z+d p^{r-e_p}$, since
\[
 (z+d p^{r-e_p})^3\equiv
 z^3+d(3/p^{e_p})z^2 p^r\pmod{p^{r+1}} .
\]
The coefficient of $d p^r$ is a unit, so one choice of $d\bmod p$
solves the congruence modulo $p^{r+1}$. At $p=3$ this may change
the root modulo $p^r$, but only existence for each prescribed
tuple is needed. There are at least $p^{6(k-3)}$ solutions,
so $\sigma_p(\mathbf1)\ge p^{-18}>0$. The absolute convergence
above now gives $\mathfrak S(\mathbf1)>0$.

Finally put $c_\infty=\sigma_\infty\zeta(4)/\zeta(7)>0$.
By \eqref{eq:limit} there is an $X_0\ge1$ such that
$\CC(X)\ge c_\infty/2$ for $X\ge X_0$. By \eqref{eq:fibres},
\[
 \inf_{X\ge1}\CC(X)\ge
 \min\left\{c_\infty/2,\ X_0^{-6}
       \mathfrak J(\mathbf1)\mathfrak S(\mathbf1)\right\}>0 .
\]
This proves the positivity assertion without using
\eqref{eq:boxrho}.
\end{proof}

\begin{proof}[Proof of Theorem~\ref{th:box}]
Combine \eqref{eq:limit}, the absolute bound for \eqref{eq:series}
and Proposition~\ref{pr:pos}. For \eqref{eq:box}, use \eqref{eq:six}
and take $\rho=1/4-\eps$ in \eqref{eq:boxrho} for $0<\eps<1/4$.
Larger $\eps$ follow by weakening the bound.
\end{proof}

\subsection{Averaging the lattice point errors}\label{sec:average}

Here we use only \eqref{eq:boxrho} and \eqref{eq:absseven}.
For $Y\ge1$ let $\mathcal Y(Y)$ consist of the primitive
$\by\in\Z^7$ with $0<|y_i|\le Y$ for every $i$. For each
such $\by$ and $L\ge0$, let $C_{\by}(L)$ count integral
solutions $\bx$ of $G(\bx,\by)=0$ with $0<|x_i|\le L$
for every $i$. Let $C_{\by}^*(L)$ count the primitive ones.

\begin{lemma}\label{lem:average}
Let $L>0$ and $Y\ge1$. For arbitrary real numbers
$0\le L_{\by}\le L$ we have
\begin{equation}\label{eq:avg}
 \sum_{\by\in\mathcal Y(Y)}
 \left|C_{\by}^*(L_{\by})-
       \frac{L_{\by}^6}{\zeta(6)}w(\by)\right|
 \ll L^5Y^{9/2}.
\end{equation}
\end{lemma}

\begin{proof}
First omit the primitivity condition on $\bx$ and the factor
$1/\zeta(6)$. Put $H_0=\sqrt Y$. If $L\le H_0$, then
\[
 \sum_{\by\in\mathcal Y(Y)}
 \left|C_{\by}(L_{\by})-L_{\by}^6w(\by)\right|
 \le R(L,Y)+L^6\sum_{\by\in\mathcal Y(Y)}w(\by)
 \ll L^6Y^4\le L^5Y^{9/2}.
\]
We extend $R(L,Y)$ by zero for $L<1$. For $L\ge1$ we used
\eqref{eq:boxrho}. Also $w(\by)\le 2^6\norm{\by}_\infty^{-3}$
and $O(m^6)$ integral vectors have maximum norm $m$.

Suppose $L\ge H_0$. Recall $j,m,\ell_{\by}$ and $\Omega_{\by}$
from Section~\ref{sec:peyre}, so $m=|y_j|^3=\norm{\by}_\infty^3$.
Eliminating $x_j$ gives, for $t>0$,
\[
 C_{\by}(t)=\#(\Lambda_{\by}\cap t\Omega_{\by}),\qquad
 \Lambda_{\by}=\{\mathbf z\in\Z^6:
                  \ell_{\by}(\mathbf z)\equiv0\pmod m\}.
\]
Indeed $x_j=-\ell_{\by}(\mathbf z)/y_j^3$, where
$\mathbf z=(x_i)_{i\ne j}$. Primitivity of $\by$ gives
$\gcd(y_1^3,\ldots,y_7^3)=1$, so $\ell_{\by}$ maps onto
$\Z/m\Z$ and $\det\Lambda_{\by}=m$.

Write $\lambda_i$ for the least radius of a Euclidean ball
centred at the origin containing $i$ independent vectors of
$\Lambda_{\by}$, $1\le i\le6$. For each of the seven choices of $j$,
the sets $t\Omega_{\by}$ form a fixed semialgebraic family with
bounded fibres. Every projection onto $k$ coordinate axes has
volume at most $(2t)^k$. The lattice point theorem of
Barroero and Widmer \cite[Theorem~1.3]{BW} therefore gives
\begin{equation}\label{eq:bw}
 \big|C_{\by}(t)-t^6 w(\by)\big|
 \ll 1+\sum_{k=1}^5\frac{t^k}{\lambda_1\cdots\lambda_k}.
\end{equation}
Here $t^6 w(\by)=\vol(t\Omega_{\by})/\det\Lambda_{\by}$.
The bound also holds at $t=0$. For a related application see
Bernert and Derenthal \cite[\S5.3]{BD}.

We estimate the products of minima by counting short vectors.
Write $K_{\by}=\#(\Lambda_{\by}\cap[-H_0,H_0]^6)$.
Choose independent lattice vectors $\mathbf v_i$ of lengths
$\lambda_i$. For $1\le k\le5$ the vectors
$\sum_{i=1}^k a_i\mathbf v_i$ with integers
$0\le a_i\le H_0/(6\lambda_i)$ are distinct and belong to
the cube. Hence
\[
 K_{\by}\ge\prod_{i=1}^k
   \left(1+\left\lfloor\frac{H_0}{6\lambda_i}\right\rfloor\right)
 \ge\frac{(H_0/6)^k}{\lambda_1\cdots\lambda_k}.
\]
For $t=L_{\by}$ the right hand side of \eqref{eq:bw} is
$O(K_{\by}(L/H_0)^5)$, since $K_{\by}\ge1$ and $L\ge H_0$.

Each vector counted by $K_{\by}$ lifts to a distinct solution
$\bx$ with $\norm{\bx}_\infty\le6H_0$, since
$|\ell_{\by}(\mathbf z)|\le6mH_0$. Some $x_i$ may vanish.
Write $F_{X,Y}$ for \eqref{eq:F}. Allowing $x=0$ adds $2\lfloor Y\rfloor$.
After dropping primitivity in $\by$ we use orthogonality and
\eqref{eq:absseven}. Taking absolute values here requires control
of $\int_\T|F|^7$ beyond the signed integral in \eqref{eq:orth}.
\begin{align*}
 \sum_{\by\in\mathcal Y(Y)}K_{\by}
 &\le\int_\T\big(F_{6H_0,Y}(\alpha)+2\lfloor Y\rfloor\big)^7\dd\alpha\\
 &\ll \int_\T|F_{6H_0,Y}(\alpha)|^7\dd\alpha+Y^7
 \ll H_0^6Y^4+Y^7\ll Y^7.
\end{align*}
This explains the choice $H_0=\sqrt Y$. Summing
\eqref{eq:bw} now costs $O(Y^7(L/H_0)^5)=O(L^5Y^{9/2})$.

Finally let $\mu$ be the M\"obius function. Dividing all
seven coordinates of $\bx$ by their common divisor gives
\[
 C_{\by}^*(t)-\frac{t^6 w(\by)}{\zeta(6)}
 =\sum_{d\ge1}\mu(d)\big(C_{\by}(t/d)-(t/d)^6w(\by)\big).
\]
Here $C_{\by}(t/d)=0$ for $d>t$. Take $t=L_{\by}$ and
apply the bound for $C_{\by}$ with $L/d$ in place of $L$.
The convergence of $\sum_{d\ge1}d^{-5}$ gives \eqref{eq:avg}.
\end{proof}

\section{Counting points of bounded height}\label{sec:height}

\subsection{The two projections}\label{sec:projections}

Assume \eqref{eq:moment} and fix $\rho$ as in \eqref{eq:rho}.
We compute the leading coefficient independently from each projection.

\begin{proposition}\label{pr:two}
The limits in \eqref{eq:AD} exist. Uniformly for $S,T\ge1$,
\begin{align}
 M(S,T)&=T A(S)+O(ST^{1-\rho/4}),&
 A(S)&=\CP S+O(S^{23/24}),\label{eq:A}\\
 M(S,T)&=S D(T)+O(S^{5/6}T^{9/8}),&
 D(T)&=\CP T+O(T^{3/4}).\label{eq:D}
\end{align}
Moreover,
\begin{equation}\label{eq:positiveA}
 A(S)=\frac{1}{4\zeta(4)}
   \sum_{\substack{\bx\in\Z^7,\ 0<|x_i|\le S^{1/6}\ (1\le i\le 7)\\
                    \gcd(x_1,\ldots,x_7)=1}}
       \mathfrak J(\bx)\mathfrak S(\bx).
\end{equation}
Each summand is nonnegative, and $A(S)\asymp S$ for $S\ge1$.
\end{proposition}

\begin{proof}
Put $X=S^{1/6}$ and $Y=T^{1/4}$. Each projective point has
four primitive pairs of representatives. Inverting
the common divisor of each block separately, \eqref{eq:boxrho}
gives
\begin{align*}
 M(S,T)
 &=\frac14\sum_{1\le d\le X}\sum_{1\le h\le Y}
       \mu(d)\mu(h) R(X/d,Y/h)\\
 &=\frac{ST}{4\zeta(4)}
       \sum_{1\le d\le X}\frac{\mu(d)}{d^6}\CC(X/d)
    +O\big(STY^{-\rho}\big).
\end{align*}
Here $\sum_{h>Y}h^{-4}\ll Y^{-3}$ and
$\sum_{d,h\ge1}d^{-6}h^{-4+\rho}<\infty$.
Dividing by $T$ and taking the limit, we obtain from \eqref{eq:limit}
\begin{equation}\label{eq:explicitA}
 A(S)=\frac{S}{4\zeta(4)}
      \sum_{1\le d\le X}\frac{\mu(d)}{d^6}\CC(X/d)
 =\CP S+O\big(SX^{-1/4}\big),
\end{equation}
since $\sum_{d>X}d^{-6}\ll X^{-5}$ and
$\sum_{d\ge1}d^{-23/4}<\infty$.

To remove the signs from \eqref{eq:explicitA}, let $d\ge1$ be
an integer. Changing variables gives
$\mathfrak J(d\bx)=d^{-1}\mathfrak J(\bx)$.
At a prime $p$ let $a$ be the exponent of $p$ in $d$. For $k>a$,
\[
 \#\{\by\bmod p^k:G(d\bx,\by)\equiv0\pmod{p^k}\}
 =p^{7a}\#\{\by\bmod p^{k-a}:G(\bx,\by)\equiv0\pmod{p^{k-a}}\}.
\]
After division by $p^{6k}$ and passage to the limit this
gives $\sigma_p(d\bx)=p^a\sigma_p(\bx)$. Consequently
\[
 \mathfrak S(d\bx)=d\mathfrak S(\bx),\qquad
 \mathfrak J(d\bx)\mathfrak S(d\bx)
       =\mathfrak J(\bx)\mathfrak S(\bx).
\]
Insert \eqref{eq:fibres} in \eqref{eq:explicitA} and group by
the vector $d\bx$. The weight on a vector of common divisor $g$
is $\sum_{d\mid g}\mu(d)$, giving \eqref{eq:positiveA}.
Proposition~\ref{pr:pos} gives a positive summand at $\mathbf1$
for all $S\ge1$, and \eqref{eq:explicitA} gives $A(S)\sim\CP S$.
Together they give the asserted two-sided bound. This argument
uses no asymptotic formula on an individual cubic fibre.

For the hyperplane fibres, apply Lemma~\ref{lem:average} with
$L_{\by}=L=X$. This gives
\[
 M(S,T)=\frac14\sum_{\by\in\mathcal Y(Y)} C_{\by}^*(X)
       =S D(T)+O(X^5Y^{9/2}),
\]
where
\begin{equation}\label{eq:explicitD}
 D(T)=\frac{1}{4\zeta(6)}
       \sum_{\by\in\mathcal Y(T^{1/4})}w(\by).
\end{equation}
Indeed $X^5Y^{9/2}=S^{5/6}T^{9/8}=o(S)$ for fixed $T$.

We evaluate this sum directly. On the positive orthant $w$ is
nonincreasing in each coordinate. To see this, fix $i$ and write
$a=y_i^3$. By the convolution in Lemma~\ref{lem:slice},
\[
 w(\by)=\frac1a\int_{-a}^a f(t)\dd t,
 \qquad f=\mathop{*}_{\ell\ne i}
   \left(y_\ell^{-3}\mathbf1_{[-y_\ell^3,y_\ell^3]}\right),
\]
where $*$ denotes convolution and $\mathbf1$ an indicator.
The function $f$ is even and nonincreasing on $[0,\infty)$.
Indeed, for any even function $g$ nonincreasing on $[0,\infty)$
and locally integrable, the derivative of
$\int_{t-c}^{t+c}g(u)\dd u$ is $g(t+c)-g(t-c)\le0$ for almost
all $t>0$ and each $c>0$. The integral is locally absolutely
continuous. Iterating proves the assertion for $f$, so the
average $2\int_0^1 f(au)\dd u$ is nonincreasing in $a$. Rounding
each coordinate down on $[1,Y]^7$ and up on $(0,\lfloor Y\rfloor]^7$
gives, respectively, the lower and upper bounds
\[
 \int_{[1,Y]^7}w(\by)\dd\by
 \le \sum_{1\le y_1,\ldots,y_7\le Y}w(\by)
 \le \int_{(0,Y]^7}w(\by)\dd\by .
\]
The difference of the integrals is
$O(\int_{(0,Y]^6}\norm{\mathbf z}_\infty^{-3}\dd\mathbf z)=O(Y^3)$,
by covering the omitted region with seven strips of width one.
Since $w$ is invariant under signs and homogeneous of degree $-3$,
summing over all orthants gives $\sigma_\infty Y^4+O(Y^3)$.
M\"obius inversion in \eqref{eq:explicitD} now yields
\[
 4\zeta(6)D(T)
 =\sum_{1\le h\le Y}\frac{\mu(h)}{h^3}
   \left(\sigma_\infty(Y/h)^4+O((Y/h)^3)\right)
 =\frac{\sigma_\infty Y^4}{\zeta(7)}+O(Y^3).
\]
Here $\sum_{h\le Y}h^{-6}\ll 1$ and
$Y^4\sum_{h>Y}h^{-7}\ll Y^{-2}$.
Together with the lattice estimate this proves \eqref{eq:D}.
\end{proof}

As in Corollary~\ref{cor:unit}, sign symmetry in
\eqref{eq:positiveA} and \eqref{eq:explicitD} gives
\begin{equation}\label{eq:unit}
 A(1)=\frac{32}{\zeta(4)}\mathfrak J(\mathbf1)\mathfrak S(\mathbf1)>0,
 \qquad
 D(1)=\frac{32}{\zeta(6)}w(\mathbf1)>0.
\end{equation}
For $\eps>0$ use \eqref{eq:six} to take $(p,\theta)=(6,0)$ and
$\max(0,1/4-4\eps)<\rho<1/4$ in \eqref{eq:A}. The error is then
$O_\eps(ST^{15/16+\eps})$. Combining this with \eqref{eq:D} gives
\[
 M(1,B)=A(1)B+O_\eps(B^{15/16+\eps}),\qquad
 M(B,1)=D(1)B+O(B^{5/6}).
\]
These sets are disjoint since seven signs cannot sum to zero.

For the integral count, fixing $Y=1$ illustrates why the limit
in \eqref{eq:box} is taken in $Y$. Absorbing the signs of the
$y_i$ into the $x_i$ and using \eqref{eq:bw} gives
$R(X,1)=2^7w(\mathbf1)X^6+O(X^5)$. By monotonicity and homogeneity,
$w(\by)\ge w(\mathbf1)\norm{\by}_\infty^{-3}$ almost everywhere.
Integrating over $[-1,1]^7$ in \eqref{eq:slice} gives
\[
 \lim_{X\to\infty}\CC(X)
 =\frac{\zeta(4)}{\zeta(7)}\sigma_\infty
 \ge\frac{\zeta(4)}{\zeta(7)}\,2^7 w(\mathbf1)
   \int_0^1 7r^3\dd r>2^7w(\mathbf1).
\]

\subsection{Comparison with Schindler's summation theorem}\label{sec:schindler}

For positive integers $\ell,m$ let $h(\ell,m)$ count points of
$U(\Q)$ with primitive norms exactly $\ell,m$, respectively.
Since $\rho<1/4$, the relative error in replacing $M(L^6,K^4)$
by $\CP L^6 K^4$ is $O(L^{-1/4}+K^{-\rho})$ by \eqref{eq:A}. Thus
\[
 \sum_{\ell\le L,\ m\le K}h(\ell,m)=M(L^6,K^4)
 =\CP L^6 K^4+O\big(L^6 K^4\min(L,K)^{-\rho}\big)
 \quad(L,K\ge1).
\]
Extend $M(S,T)$ by zero when either argument is zero and set
$A(0)=D(0)=0$. Taking differences in \eqref{eq:D} and \eqref{eq:A}
respectively gives
\begin{align*}
 \sum_{\ell\le L}h(\ell,m)
 &=\big(D(m^4)-D((m-1)^4)\big)L^6
    +O(m^{9/2}L^5),\\
 \sum_{m\le K}h(\ell,m)
 &=\big(A(\ell^6)-A((\ell-1)^6)\big)K^4
    +O\big(\ell^6 K^{4-\rho}\big).
\end{align*}
The leading coefficients are nonnegative by monotonicity.
Since $m^{9/2}L^5\le m^6L^{6-\rho}$, these bounds verify
conditions (I) and (II) of \cite[\S9]{Schindler} with parameters
$(\CP,\rho,6,4,1,6)$, including the ranges $m\le L$ and $\ell\le K$.
Thus \cite[Theorem~9.1]{Schindler} gives a two-term asymptotic for
$\sum_{\ell^6m^4\le B}h(\ell,m)=N(B)$ with some power saving.
We sum directly below to obtain \eqref{eq:C1} and the explicit exponent.

\subsection{Points with a vanishing subsum}

Write $N_{\rm sub}(B)$ for the number of points counted by $N(B)$
such that $\sum_{i\in E}x_iy_i^3=0$ for some nonempty proper
subset $E$ of $\{1,\ldots,7\}$.

\begin{proposition}\label{pr:proper}
For every $\eps>0$, as $B\to\infty$,
\begin{equation}\label{eq:submain}
 B^{5/6}\ll N_{\rm sub}(B)\ll_\eps B^{7/8+\eps}.
\end{equation}
More generally, under \eqref{eq:moment} and \eqref{eq:rho},
\begin{equation}\label{eq:subtransfer}
 N_{\rm sub}(B)\ll_\eps B^{1-\Delta/4+\eps},\qquad
 \Delta=\frac{3(7-p)-7\theta}{p}.
\end{equation}
\end{proposition}

\begin{proof}
A vanishing subsum has a vanishing complement. A single term
cannot vanish on $U$, so the only possible block sizes are
$2+5$ and $3+4$. For $2\le j\le5$, let $R_j(X,Y)$ count the
solutions of $\sum_{i=1}^j x_i y_i^3=0$ with
$0<|x_i|\le X$ and $0<|y_i|\le Y$. Orthogonality,
\eqref{eq:mixed} at exponent $j$ and H\"older's inequality
on the probability space $\T$ give
\begin{align*}
 R_j(X,Y)
 &\le\int_\T |F|^j\dd\alpha
 \ll_\eps X^{j-1}Y^\eps
     \left(\int_\T |f_Y|^p\dd\alpha\right)^{j/p}\\
 &\ll_\eps X^{j-1}Y^{j(1-(3-\theta)/p)+\eps},
\end{align*}
where we used \eqref{eq:moment} and rescaled $\eps$.
Each partition is determined by its smaller block. A solution may
occur in several partitions, so the number of integral pairs with
a vanishing proper subsum is at most
\[
 \binom72 R_2(X,Y)R_5(X,Y)+\binom73 R_3(X,Y)R_4(X,Y)
 \ll_\eps X^5Y^{4-\Delta+\eps}.
\]
Since $\theta<(7-p)/4-\rho$, we have
$p(\Delta-\rho)>(7-p)(5/4+\rho)>0$. Also
$\Delta\le3(7-p)/p\le1/2$, whence
$X^5Y^{4-\Delta}\le (X^6Y^4)^{1-\Delta/4}$.
Take $X,Y$ to be powers of two. If a pair of primitive vectors
of norms in $(X/2,X]$ and $(Y/2,Y]$ has height at most $B$,
then $X^6Y^4\le 2^{10}B$. Summing over
$O((1+\log B)^2)$ such rectangles and reducing $\eps$ gives
\eqref{eq:subtransfer}. Now \eqref{eq:six} allows $p=6$ and
$\theta=0$, so $\Delta=1/2$ and the upper bound in
\eqref{eq:submain} follows.

For the lower bound set $\by=\mathbf1$. Choose a primitive
positive integral vector $(a_1,\ldots,a_5)$ with each entry at most
$L=B^{1/6}/4$ and put
\[
 \bx=(a_1,-a_1,a_2,a_3,a_4,a_5,-a_2-a_3-a_4-a_5).
\]
Both vectors are primitive and every coordinate is nonzero.
The first two terms cancel, and $H(P)\le(4L)^6=B$.
Since $x_1>0$ and $\bx$ is primitive, distinct tuples give
distinct projective points. Their number is
\[
 \sum_{1\le h\le L}\mu(h)\lfloor L/h\rfloor^5
 =\frac{L^5}{\zeta(5)}+O(L^4).
\]
This proves the lower bound.
\end{proof}

With \eqref{eq:K} alone, \eqref{eq:subtransfer} gives the exponent
$7/8+7/24000+\eps$. Even without \eqref{eq:six}, Hua's lemma
\cite[Lemma~2.5]{Vaughan} and H\"older's inequality give
$\int_\T|f_Y|^j\dd\alpha\ll_\eps Y^{j/2+\eps}$ for $2\le j\le4$
and $\int_\T|f_Y|^5\dd\alpha\ll_\eps Y^{11/4+\eps}$ by interpolation
between the fourth and eighth moments. Then \eqref{eq:mixed} bounds
the two products together by $O_\eps(X^5Y^{15/4+\eps})$, giving
$N_{\rm sub}(B)\ll_\eps B^{15/16+\eps}$ by the same summation.

\subsection{Summation under the height constraint}

For the hyperbola method on products of projective spaces see
Blomer and Br\"udern \cite{BB} and Zhao \cite{ZhaoMulti}.
Here \eqref{eq:avg} allows us to vary the cutoff on each hyperplane.

\begin{proof}[Completion of the proof of Proposition~\ref{pr:transfer}]
Let $B>1$, choose $1\le W\le B$ and put $L=B/W$. Write $N_-(B)$ and $N_+(B)$
for the contributions to $N(B)$ from $v(P)\le W$ and $v(P)>W$,
respectively. We integrate against the step functions $A,D$
in the sense of Stieltjes, extending them by zero below $1$.
In particular the integrals over closed intervals starting at
$1$ include the masses in \eqref{eq:unit}.

On $Y/2<\norm{\by}_\infty\le Y$, the cutoff on $\norm{\bx}_\infty$
is $(B/\norm{\by}_\infty^4)^{1/6}\le2^{2/3}B^{1/6}Y^{-2/3}$.
Set it to zero outside this shell. By \eqref{eq:avg} the error is
$O((B^{1/6}Y^{-2/3})^5Y^{9/2})=O(B^{5/6}Y^{7/6})$.
Summing over $Y=2^{-j}W^{1/4}\ge1$, $j\ge0$, dividing by four
for the signs and using \eqref{eq:explicitD} gives
\begin{equation}\label{eq:small}
 N_-(B)=B\int_{[1,W]}\frac{\dd D(t)}t
           +O(B^{5/6}W^{7/24}).
\end{equation}

Since $u(P)v(P)\le B$, we have $u(P)\le L$. We claim that
\begin{equation}\label{eq:large}
 N_+(B)=\int_{[1,L]}\left(\frac Bt-W\right)\dd A(t)
            +O(BW^{-\rho/8}).
\end{equation}
To prove this, take $S=2^{-j}L\ge1$ for $j\ge0$ and put $T=B/S$.
Partition $(S/2,S]$ into $K=\lceil T^{\rho/8}\rceil$ equal
intervals. For one such interval $(a,b]$ set
\[
 M_{a,b}(z)=M(b,z)-M(a,z),\qquad A_{a,b}=A(b)-A(a),
\]
where $M(t,z)=0$ for $t<1$. The count on this interval lies
between
\[
 M_{a,b}(B/b)-M_{a,b}(W)
 \quad\text{and}\quad
 M_{a,b}(B/a)-M_{a,b}(W).
\]
Since $1\le W\le T\le B/b\le B/a\le2T$, equation \eqref{eq:A}
replaces $M_{a,b}(z)$ at each of these arguments by
$zA_{a,b}+O(ST^{1-\rho/4})$. As $A$ is nondecreasing, the
integral of $(B/t-W)\dd A(t)$ over $(a,b]$ lies between the
same two main terms. Their difference is
\[
 B(1/a-1/b)A_{a,b}\ll (T/K)A_{a,b}.
\]
Using $\sum A_{a,b}\le A(S)\ll S$, the total error on the shell
is therefore
\[
 \ll KST^{1-\rho/4}+\frac{ST}K\ll BT^{-\rho/8}.
\]
Summing the geometric series over $T=2^jW$ proves
\eqref{eq:large}.

Partial summation in \eqref{eq:small} and \eqref{eq:large}
gives
\begin{align*}
 N(B)
 = B\left(\frac{D(W)}W+
     \int_1^W\frac{D(t)}{t^2}\dd t+
     \int_1^L\frac{A(t)}{t^2}\dd t\right)
+O\big(B^{5/6}W^{7/24}+BW^{-\rho/8}\big).
\end{align*}
The upper endpoint at $L$ contributes nothing since $B/L=W$.
The term $BD(W)/W$ supplies the first summand in \eqref{eq:C1}.
By Proposition~\ref{pr:two},
\[
 \frac{D(W)}W=\CP+O(W^{-1/4}),\qquad
 \int_W^\infty\frac{|D(t)-\CP t|}{t^2}\dd t\ll W^{-1/4},
 \qquad
 \int_L^\infty\frac{|A(t)-\CP t|}{t^2}\dd t\ll L^{-1/24}.
\]
In particular \eqref{eq:C1} converges absolutely. Subtracting
$\CP t$ in the two integrals and using $\log W+\log L=\log B$
gives
\[
 \left|N(B)-\CP B\log B-C_1B\right|
 \ll B^{5/6}W^{7/24}+BW^{-\rho/8}+BW^{-1/4}+BL^{-1/24}.
\]
Write $d=4/(7+3\rho)$ and take $W=B^d$ to balance the first two
errors. The savings in the four terms satisfy
\[
 \frac16-\frac{7d}{24}=\frac{d\rho}{8}=\eta(\rho),\qquad
 \frac d4>\eta(\rho),\qquad
 \frac{1-d}{24}-\eta(\rho)=\frac{1-3\rho}{8(7+3\rho)}>0 ,
\]
since $0<\rho<1/4$. This proves the error bound.
Proposition~\ref{pr:peyre} identifies $\CP$. Since
$\eta(\rho)<1/62<1/16$, the classical estimate following
Proposition~\ref{pr:proper} suffices to remove the points with
a vanishing proper subsum.
\end{proof}

\begin{proof}[Proof of Theorem~\ref{th:main}]
By Lemma~\ref{lem:six} take $(p,\theta)=(6,0)$ in
Proposition~\ref{pr:transfer}. As $\rho\uparrow1/4$ we have
$d\to16/31$, and the four savings tend to $1/62$, $1/62$,
$4/31$ and $5/248$, respectively.
Given $\eps>0$, fix $0<\rho<1/4$ with $\eta(\rho)>1/62-\eps$.
This gives \eqref{eq:main} with or without the vanishing subsums.
\end{proof}

\subsection{The height zeta function}

\begin{corollary}\label{cor:zeta}
For complex $s$ with $\operatorname{Re}s>1$ the height zeta function
\[
 Z_U(s)=\sum_{P\in U(\Q)} H(P)^{-s}
\]
converges absolutely. It extends meromorphically to
$\operatorname{Re}s>61/62$, with a single pole at $s=1$ and
principal part
\[
 \frac{\CP}{(s-1)^2}+\frac{\CP+C_1}{s-1}.
\]
\end{corollary}
\begin{proof}
Put $E(t)=N(t)-\CP t\log t-C_1t$. Partial summation gives absolute
convergence for $\operatorname{Re}s>1$ and
\[
 Z_U(s)=\frac{s\CP}{(s-1)^2}+\frac{sC_1}{s-1}
       +s\int_1^\infty E(t)t^{-s-1}\dd t .
\]
For every $\eps>0$ apply \eqref{eq:main} with $\eps/2$.
On $\operatorname{Re}s\ge61/62+\eps$ the absolute value of
the integrand is $O_\eps(t^{-1-\eps/2})$. This gives local
uniform convergence in the stated half-plane and bounds the
last term by $O_\eps(|s|)$ on each such closed half-plane.
\end{proof}

\subsection*{Acknowledgements}

This work is supported by the National Natural Science Foundation of China
(Grant Nos.\ 12571002, 12501007 and 12526407), Young Elite Scientists
Sponsorship Program by Henan Association for Science and Technology
(Grant No.\ 2026HYTP001), High-level Talent Research Start-up Project
Funding of Henan Academy of Sciences (Grant Nos.\ 241819033, 252019083 and
242019104) and High-level Achievement Award and Cultivation Project Funding
of Henan Academy of Sciences (Grant Nos.\ 20262319007, 20262319001 and
20262319003).

\subsection*{AI Declaration}
ChatGPT 6.3 is used to polish the presentation and check the errors. The author is
responsible for verifying all statements, proofs and references
in this manuscript.

\def\bibsection{\section*{References}}
\setlength{\bibsep}{1pt plus .5pt minus .5pt}
\newcommand{\doiurl}[1]{\href{https://doi.org/#1}{\nolinkurl{doi:#1}}}

\end{document}